\documentclass[12pt]{amsart}
\usepackage{amsmath, amssymb}
\usepackage[margin=1in]{geometry}
\usepackage{pdfrender,xcolor}
\usepackage{tikz}
\usepackage{mathtools}
\usepackage{multicol}
\usepackage{enumitem, multicol}
\usepackage{setspace}

\usepackage{hyperref} \hypersetup{ colorlinks=true, linkcolor=blue, citecolor=blue, urlcolor=blue }

\newtheorem{theorem}{Theorem}[section]
\newtheorem*{theorem*}{Theorem}

   \newtheorem{corollary}[theorem]{Corollary}
  
     \theoremstyle{definition} 
     
      \newtheorem{example}[theorem]{Example} 
      
       \newtheorem{Open Prob}[theorem]{Open Problem}
        \newtheorem{remark}[theorem]{Remark} 
        \numberwithin{equation}{section}
\newtheorem{athm}{Theorem}

\begin{document}
\title{Bloch radius for meromorphic harmonic mappings}

\author{Md Firoz Ali}
\address{Md Firoz Ali,
 National Institute of Technology Durgapur, West Bengal, India}
\email{fali.maths@nitdgp.ac.in, ali.firoz89@gmail.com}

\author{Shaesta Azim }
\address{Shaesta Azim, National Institute of Technology Durgapur, West Bengal, India}
\email{taefaazim547@gmail.com}



\begin{abstract}
In this paper, we investigate the Bloch radius $B_f$ of planar meromorphic harmonic mappings $f = h + \overline{g}$ belonging to the class $Har_p(\mathbb{D})$, where $h$ is analytic in $\mathbb{D} \setminus \{p\}$ with a simple pole at $p \in (0,1)$ and $g$ is analytic in $\mathbb{D}$. While recent works have established positive lower bounds for the radii of schlicht disks across normalized subclasses such as $K$-quasiregular, $(K,K')$-elliptic, and open mappings in $Har_p(\mathbb{D})$, we prove that $B_f = \infty$ for every mapping $f \in Har_p(\mathbb{D})$. We also illustrate this phenomenon via a normalized meromorphic harmonic Koebe mapping and note how it recovers the corresponding result for analytic meromorphic functions.
\end{abstract}

\thanks{}

\maketitle
\pagestyle{myheadings}
\markboth{Md Firoz Ali and Shaesta Azim}{Bloch radius for meromorphic harmonic mappings}

\section{Introduction and Preliminaries}

\subsection{Classical Bloch and Landau Constant}
Let $\mathbb{C}$ denote the complex plane. For $a \in \mathbb{C}$ and $r > 0$, let $\mathbb{D}(a,r) := \{z \in \mathbb{C} : |z - a| < r\}$ with $\mathbb{D}_r := \mathbb{D}(0,r)$ and $\mathbb{D} := \mathbb{D}_1$. Let $\mathcal{A}(\mathbb{D})$ be the class of all analytic functions on $\mathbb{D}$, and consider the normalized subclass $\mathcal{A}_1 := \{f \in \mathcal{A}(\mathbb{D}) : f'(0) = 1\}$.\\

For a continuous mapping $f$ defined on the unit disk $\mathbb{D}$, an open disk $\mathbb{D}(w_0, r) \subset f(\mathbb{D})$ is called a schlicht (or univalent) disk for $f$ if there exists a subdomain $U \subseteq \mathbb{D}$ such that $f$ maps $U$ univalently onto $\mathbb{D}(w_0, r)$.
The supremum of the radii of all schlicht disks contained in $f(\mathbb{D})$ is called the Bloch radius of $f$ and is denoted by $B_f$ (with the convention $B_f := 0$ if $f(\mathbb{D})$ contains no schlicht disk).
One of the foundational results of geometric function theory is Bloch's theorem  \cite{Bloch-1924}, which states that for every function $f\in\mathcal{A}_1$, the image $f(\mathbb{D})$ contains a schlicht disk of radius at least $B$, where $B > 0$ is an absolute constant independent of $f$.
In 1929, Landau \cite{Landau-1929} formalized the Bloch and Landau constants
$$
B := \inf \left\{ B_f : f \in \mathcal{A}_1 \right\} \quad \text{and} \quad L := \inf \left\{ L_f : f \in \mathcal{A}_1 \right\},
$$
where $L_f$ denotes the supremum of the radii of all disks (not necessarily univalent) contained in $f(\mathbb{D})$.
The classical Landau theorem \cite{Landau-1929} states that if $f \in \mathcal{A}_1$ satisfies $f(0) = 0$ and $\vert{}f(z)\vert{} \le M$ for all $z \in \mathbb{D}$, then $f$ is univalent in $\mathbb{D}_{r_0}$ and $f(\mathbb{D}_{r_0})$ contains the disk $\mathbb{D}_{\sigma_0}$, where
$$
    r_0 = \frac{1}{M + \sqrt{M^2 - 1}} \quad \text{and} \quad \sigma_0 = M r_0^2.
$$
This result is sharp, as demonstrated by the extremal function $f_0(z) = Mz\left(\frac{1 - Mz}{M - z}\right)$. The exact values of $B$ and $L$ are not known although the lower and upper bounds are available in the literature.


\subsection{Bloch Constant for Meromorphic Functions}

Let $\mathcal{M}(\lambda)$ denote the class of all meromorphic functions $f$ in $\mathbb{D}$ having a pole at $\lambda \in (0,1]$ (where for $\lambda = 1$, $f$ is understood to extend meromorphically to a neighborhood of $z = 1$ with a pole at $1$), and let $\mathcal{M}_1(\lambda) := \{ f \in \mathcal{M}(\lambda) : f'(0) = 1 \}$.
For any $f \in \mathcal{M}_1(\lambda)$, let $L_f(\lambda)$ and $B_f(\lambda)$ denote the radii of the largest disk and the largest schlicht disk, respectively, contained within the image $f(\mathbb{D})$. The Landau and Bloch constants for the class $\mathcal{M}_1(\lambda)$ are then defined by
$$L(\lambda) = \inf \{ L_f(\lambda) : f \in \mathcal{M}_1(\lambda) \} \quad \text{and} \quad B(\lambda) = \inf \{ B_f(\lambda) : f \in \mathcal{M}_1(\lambda) \}.$$
When $\lambda = p \in (0,1)$ is a simple pole of $f$, we adopt the notation $\mathcal{A}(p)$ and $\mathcal{A}_1(p)$ for the corresponding classes of functions with a simple pole at $p$. In \cite{Bhowmik-Sen-2023a, Bhowmik-Sen-2023b}, Bhowmik and Sen studied Bloch-type theorems for functions in $\mathcal{A}_1(p)$, establishing positive lower bounds for $B(p)$ and $L(p)$ in terms of $p$, $B$, and $L$, namely,
$$
    B(p) \ge \frac{4pB}{(1+p)^2} \quad \text{and} \quad L(p) \ge \frac{4pL}{(1+p)^2}.
$$
Although these lower bounds were initially conjectured to yield the exact values of $B(p)$ and $L(p)$ \cite{Bhowmik-Sen-2023b}, a deeper analysis of the mapping behavior near the singularity reveals a striking phenomenon. In \cite{Ali-Azim-2026}, the present authors disproved this conjecture by showing that $B_f(\lambda) = \infty$ for every $f \in \mathcal{M}_1(\lambda)$, and hence $B(\lambda) = L(\lambda) = \infty$ for all $\lambda \in (0,1]$.

\subsection{Bloch-Type Theorems for Harmonic Mappings}
To investigate how classical geometric properties extend to non-analytic settings, we now recall the basic framework of planar harmonic mappings. Let $f$ be a complex-valued $\mathcal{C}^2$ function defined on the unit disk $\mathbb{D}$. 
A complex-valued $\mathcal{C}^2$ function $f$ on $\mathbb{D}$ is \emph{harmonic} if it satisfies the complex Laplace equation $\Delta f = 4 f_{z\overline{z}} = 0$ for all $z = x + iy \in \mathbb{D}$, where $f_z = \frac{1}{2}(f_x - i f_y)$ and $f_{\overline{z}} = \frac{1}{2}(f_x + i f_y)$.
The Jacobian determinant of such a mapping is given by
$$
    J_f(z) := |f_z(z)|^2 - |f_{\overline{z}}(z)|^2, \qquad z \in \mathbb{D}.
$$
It is a well-known result (cf.\ \cite{Duren-2004}) that any harmonic mapping $f$ defined on the simply connected domain $\mathbb{D}$ admits a canonical representation of the form $f = h + \overline{g}$, where $h, g \in \mathcal{A}(\mathbb{D})$, and this decomposition is unique up to an additive constant, commonly fixed by the normalization $g(0) = 0$.
The set of all harmonic mappings in $\mathbb{D}$ is denoted by $Har(\mathbb{D})$.
By a classic theorem of Lewy \cite{Lewy-1936}, a harmonic mapping $f$ is locally univalent in $\mathbb{D}$ if and only if its Jacobian satisfies $J_f(z) \neq 0$ for all $z \in \mathbb{D}$. Consequently, by the continuity of $J_f$ and the connectedness of $\mathbb{D}$, a locally univalent harmonic mapping is either \emph{sense-preserving} ($J_f(z) > 0$) or \emph{sense-reversing} ($J_f(z) < 0$) throughout $\mathbb{D}$.\\

For a function $f$ possessing first-order partial derivatives at a point $z \in \mathbb{D}$, the maximum and minimum length distortions characterize the local directional stretching of the mapping (see \cite{Chen-Gauthier-Hengartner-2000}) and are defined by
$$
    \Lambda_f(z) := \max_{0 \leq \theta \leq 2\pi} \left| f_z(z) + e^{-2i\theta} f_{\overline{z}}(z) \right| = |f_z(z)| + |f_{\overline{z}}(z)|
$$
and
$$
    \lambda_f(z) := \min_{0 \leq \theta \leq 2\pi} \left| f_z(z) + e^{-2i\theta} f_{\overline{z}}(z) \right| = \big|\,|f_z(z)| - |f_{\overline{z}}(z)|\,\big|,
$$
respectively. Note that $|J_f(z)| = \Lambda_f(z)\lambda_f(z)$. A harmonic mapping $f \in Har(\mathbb{D})$ is $K$-quasiregular ($K \geq 1$), written $f \in Har_K(\mathbb{D})$, if $\Lambda_f(z) \leq K \lambda_f(z)$ for all $z \in \mathbb{D}$.
holds everywhere in $\mathbb{D}$.
When $f$ is univalent, this condition reduces to the standard definition of a $K$-quasiconformal mapping.
More generally, a sense-preserving harmonic map $f$ is $(K, K')$-elliptic ($K \geq 1$, $K' \geq 0$) if
$$
\Lambda_f(z)^2 \leq K \vert{}J_f(z)\vert{} + K' \qquad \text{for all } z \in \mathbb{D},
$$
which reduces to $K$-quasiregularity when $K' = 0$.\\

Unlike holomorphic functions, an arbitrary harmonic mapping normalized by $f_z(0) = 1$ and $f_{\overline{z}}(0) = 0$ need not be open or admit a positive lower bound on its Bloch radius without further distortion or topological assumptions \cite{Chen-Gauthier-Hengartner-2000}.
Chen et al. \cite{Chen-Gauthier-Hengartner-2000} established the first positive lower bounds for bounded-distortion mappings ($\Lambda_f(z) \le \Lambda$), open harmonic mappings $Har_o(\mathbb{D})$, and $Har_K(\mathbb{D})$.
Subsequent work by Liu \cite{Liu-2009}, Liu and Chen \cite{Liu-Chen-2018}, and Huang \cite{Huang-2014} obtained sharp Landau-type radii under bounded distortion, while Chen and Gauthier \cite{Chen-Gauthier-2011} established the Bloch lower bounds $\frac{2B}{K+1}$ for $Har_K(\mathbb{D})$ and $\frac{B}{4}$ for $Har_o(\mathbb{D})$. For further results in this direction, we refer the reader to \cite{Allu-Biswas-2026, Allu-Kumar-2024, Chen-Ponnusamy-Rasila-2014, Efraimidis-Gaona-Hernandez-Venegas-2017, Chen-Ponnusamy-Wang-2011, Liu-Xu-2024}.

\subsection{Bloch-Type Theorems for Meromorphic Harmonic Mappings}
Following \cite{Bhowmik-Sen-2025, Liu-Luo-Ponnusamy-2024}, we define the class of \emph{meromorphic harmonic mappings} with a simple pole at $p \in (0,1)$ by
$$
    Har_p(\mathbb{D}) := \left\{ f = h + \overline{g} : h \in \mathcal{A}(p), \, g \in \mathcal{A}(\mathbb{D}) \right\}.
$$
Clearly, every $f = h + \overline{g} \in Har_p(\mathbb{D})$ is harmonic in the punctured unit disk $\mathbb{D} \setminus \{p\}$ and admits the local Laurent--Taylor expansion
\begin{equation*}
    f(z) = \frac{m}{z - p} + \sum_{n=0}^{\infty} c_n (z - p)^n + \overline{\sum_{n=0}^{\infty} d_n (z - p)^n}, \qquad 0 < |z - p| < \min\{p, 1 - p\},
\end{equation*}
where $m \in \mathbb{C} \setminus \{0\}$ is the residue of $h$ at $z = p$. For $f \in Har_p(\mathbb{D})$, the Bloch radius $B_f$ is taken with respect to its domain of harmonicity $\mathbb{D} \setminus \{p\}$.\\

Building on the analytic theory for $\mathcal{A}(p)$, Liu et al. \cite{Liu-Luo-Ponnusamy-2024} initiated the study of Landau- and Bloch-type theorems for the class $Har_p(\mathbb{D})$.

\begin{athm}\cite{Liu-Luo-Ponnusamy-2024}\label{sp3-t-A01}
Let $ f \in Har_p(\mathbb{D}) $, $ \lambda_f(0) > 0 $, and satisfy $ |z - p|^2 \Lambda_f(z) \leq \Lambda $ in $ \mathbb{D} \setminus \{p\} $. Then $ \Lambda \geq p^2 \lambda_f(0) > 0 $, and $ f(\mathbb{D}) $ contains a disk of radius at least $ R_1 $, where\\
$$
R_1 = \dfrac{1}{8} p^3 \lambda_f(0) \left( 1 + \dfrac{64 \Lambda^2 - p^6 \lambda_f^2(0)}{8 p^3 \Lambda \lambda_f(0)} \ln \left( \dfrac{64 \Lambda^2 - p^6 \lambda_f^2(0)}{8 p^3 \Lambda \lambda_f(0) + 64 \Lambda^2 - p^6 \lambda_f^2(0)} \right) \right).
$$
\end{athm}

For $K$-quasiregular meromorphic harmonic mappings, they further obtained the following lower bound.

\begin{athm}\cite{Liu-Luo-Ponnusamy-2024}\label{sp3-t-A05}
Let $ f \in Har_p(\mathbb{D}) $, and $ \lambda_f(0) > 0 $. Suppose that $ f $ is $ K $-quasiregular in $ \mathbb{D} \setminus \{p\} $. Then $ f(\mathbb{D}) $ contains a schlicht disk of radius at least $ pK\lambda_f(0)R_2 $, where
$$
R_2 = 1 + ((4K)^2 - 1) \ln \left( 1 - \dfrac{1}{(4K)^2} \right).
$$
\end{athm}

Furthermore, Liu et al.\ \cite{Liu-Luo-Ponnusamy-2024} established two analogous versions of Theorem~\ref{sp3-t-A05} under modified hypotheses: one assuming $J_f(z) \geq 0$ in $\mathbb{D} \setminus \{p\}$, and another replacing the condition $\lambda_f(0) > 0$ with $J_f(0) \neq 0$. Shortly thereafter, Bhowmik and Sen \cite{Bhowmik-Sen-2025} broadened this framework to $(K, K')$-elliptic, $K$-quasiregular, and open meromorphic harmonic mappings. Specifically, for $(K, K')$-elliptic mappings $f \in Har_p(\mathbb{D})$, they established explicit positive lower bounds for the Bloch radius both under the weighted growth condition $|z - p|^2 \lambda_f(z) \leq \lambda$ ($\lambda_f(0) > 0$) and under the normalization $f(0) = 0$, $\lambda_f(0) = 1$. They also obtained lower bounds in terms of the classical analytic Bloch constant $B$ for normalized $K$-quasiregular and open mappings in $Har_p(\mathbb{D})$.

\begin{athm}\cite{Bhowmik-Sen-2025}\label{sp3-t-A10}
Let $ f = h + \overline{g} \in Har_p(\mathbb{D}) $ be a $(K, K')$-elliptic harmonic mapping with $ \lambda_f(0) > 0 $ and 
$|z - p|^2 \lambda_f(z) \leq \lambda $ in $ \mathbb{D} \setminus \{p\} $. Then 
$\lambda \geq p^2 \lambda_f(0) > 0$ and $ f(\mathbb{D}) $ contains a schlicht disk of radius at least $ \rho_3 $, where
$$
\rho_3 := \dfrac{p^3 N \left( 1 + (N^2 - 1) \ln(1 - N^{-2}) \right) \lambda_f(0)}{8},
$$
with
$$N = \dfrac{4 \left( K \lambda + \sqrt{K^2 \lambda^2 + 4K'} \right)}{p^3 \lambda_f(0)}.$$
\end{athm}

\begin{athm}\cite{Bhowmik-Sen-2025}\label{sp3-t-A50}
Let $ f = h + \overline{g} \in Har_p(\mathbb{D}) $ be a $(K, K')$-elliptic harmonic mapping with $ f(0) = 0 $ and $ \lambda_f(0) = 1 $. Then $ f(\mathbb{D}) $ contains a schlicht disk of radius $ \rho_4 $, where
$$\rho_4 := \dfrac{pN \left( 1 + (N^2 - 1) \ln(1 - N^{-2}) \right)}{4},$$
with
$$N = \dfrac{2}{3} \left( 2K + \sqrt{4K^2 + \dfrac{9K'}{p^2}} \right).$$
\end{athm}

\begin{athm}\cite{Bhowmik-Sen-2025}\label{sp3-t-A55}
Let $ f \in Har_p(\mathbb{D}) $ be a $ K $-quasiregular mapping and $ B $ be the classical Bloch constant for the set of all holomorphic functions in $ \mathbb{D} $.
\begin{itemize}
    \item[(i)] If $ \lambda_f(0) = 1 $, then $ f(\mathbb{D}) $ contains a schlicht disk of radius
$$ \sigma_4 := \dfrac{8pB}{(K + 1)(1 + p)^2}. $$
    \item[(ii)] If $ J_f(0) = 1 $, then $ f(\mathbb{D}) $ contains a schlicht disk of radius
$$\sigma_5 := \dfrac{8pB}{\sqrt{K}(K + 1)(1 + p)^2}.$$
\end{itemize}
\end{athm}

\begin{athm}\cite{Bhowmik-Sen-2025}\label{sp3-t-A60}
    Let $ f \in Har_p(\mathbb{D}) $ be an open map with $ f_z(0) = 1 $ and $ f_{\bar{z}}(0) = 0 $. Then $ f(\mathbb{D}) $ contains a schlicht disk of radius
$$
\sigma := \dfrac{pB}{(1 + p)^2},
$$
where $ B $ is the classical Bloch constant for the set of all holomorphic functions in $ \mathbb{D} $.
\end{athm}

While the results in \cite{Liu-Luo-Ponnusamy-2024} and \cite{Bhowmik-Sen-2025} provide explicit positive lower bounds for the Bloch radius $B_f$ across various normalized subclasses of $Har_p(\mathbb{D})$, the exact value of $B_f$ for an arbitrary mapping in $Har_p(\mathbb{D})$ remained open. In this paper, we settle this question completely by proving that $B_f = \infty$ for every $f \in Har_p(\mathbb{D})$.

\section{Main result}
In contrast to the positive lower bounds established for normalized subclasses in \cite{Bhowmik-Sen-2025, Liu-Luo-Ponnusamy-2024}, the local mapping behavior near a simple pole forces the Bloch radius of any meromorphic harmonic mapping in $Har_p(\mathbb{D})$ to be infinite. Before proving this phenomenon in full generality, we illustrate the underlying geometric mechanism through an explicit example constructed from the meromorphic Koebe function, showing that $B_f = \infty$ holds even under standard origin normalizations and Jacobian degeneracy at the origin.

\begin{example}\label{sp3-ex-05}
Fix $p \in (0,1)$ and consider the meromorphic Koebe function
$$
    k_p(z) := \frac{z}{(1 - z/p)(1 - pz)} = \frac{pz}{(p - z)(1 - pz)}, \qquad z \in \mathbb{D} \setminus \{p\},
$$
which belongs to $\mathcal{A}(p)$ with $k_p(0) = 0$, $k_p'(0) = 1$, and a simple pole at $z = p$. Define the planar harmonic mapping $f : \mathbb{D} \setminus \{p\} \to \mathbb{C}$ by
$$
    f(z) := k_p(z) + \overline{z} = \frac{pz}{(p - z)(1 - pz)} + \overline{z}, \qquad z \in \mathbb{D} \setminus \{p\}.
$$
Clearly, $f \in Har_p(\mathbb{D})$ with $f(0) = 0$ and $J_f(0) = |k_p'(0)|^2 - 1 = 0$.\\

We show directly that $B_f = \infty$.
Set
$$
    r := \frac{p(1 - p)}{3}
$$
and consider the punctured disk $\Omega_r := \{ z \in \mathbb{C} : 0 < |z - p| < r \}$. Since $p \in (0,1)$, we have $r < \frac{1}{3}\min\{p, 1 - p\}$, so $\overline{\Omega_r} \subset \mathbb{D}$. Moreover, for every $z \in \Omega_r$,
$$
    |z| < p + r < p + \frac{1 - p}{3} = \frac{1 + 2p}{3} < 1.
$$
For any two distinct points $z_1, z_2 \in \Omega_r$, a direct algebraic simplification yields
$$
    k_p(z_1) - k_p(z_2) = \frac{p^2 (z_1 - z_2)(1 - z_1 z_2)}{(p - z_1)(1 - p z_1)(p - z_2)(1 - p z_2)}.
$$
Using the estimates $|p - z_j| < r$, $|1 - p z_j| \le 1 + p|z_j| < 2$ for $j = 1, 2$, and
$$
    |1 - z_1 z_2| \ge 1 - |z_1||z_2| > 1 - \left(\frac{1 + 2p}{3}\right)^2 = \frac{4(1 - p)(2 + p)}{9} > \frac{8(1 - p)}{9},
$$
we obtain
\begin{align}\label{sp3-01}
    \left| \frac{k_p(z_1) - k_p(z_2)}{z_1 - z_2} \right|
    &= \frac{p^2 |1 - z_1 z_2|}{|p - z_1|\,|1 - p z_1|\,|p - z_2|\,|1 - p z_2|} \notag \\
    &> \frac{p^2 \cdot \frac{8(1 - p)}{9}}{r^2 \cdot 4}
     = \frac{2p^2(1 - p)}{9 \cdot \frac{p^2(1 - p)^2}{9}}
     = \frac{2}{1 - p} > 2.
\end{align}
In particular, if $f(z_1) = f(z_2)$ for some $z_1, z_2 \in \Omega_r$ with $z_1 \neq z_2$, then
$$
    \left| \frac{k_p(z_1) - k_p(z_2)}{z_1 - z_2} \right| = \left| \frac{\overline{z_2 - z_1}}{z_1 - z_2} \right| = 1,
$$
which contradicts \eqref{sp3-01}. Hence, $f$ is univalent on $\Omega_r$. Furthermore, letting $z_2 \to z_1 = z$ in \eqref{sp3-01} gives $|k_p'(z)| \ge \frac{2}{1 - p} > 2$, so
$$
    J_f(z) = |k_p'(z)|^2 - 1 > 3 > 0 \qquad \text{for all } z \in \Omega_r.
$$
Thus, $f$ is a sense-preserving, injective, continuous open mapping on $\Omega_r$.\\

Next, for any point $z$ on the outer boundary circle $\partial\mathbb{D}(p, r) = \{z \in \mathbb{C} : |z - p| = r\}$, we have $|z| < 1$ and $|1 - p z| \ge 1 - p|z| > 1 - p$, which gives
$$
    |f(z)| \le |k_p(z)| + |z| = \frac{p|z|}{|p - z|\,|1 - p z|} + |z| < \frac{p}{\frac{p(1 - p)}{3}(1 - p)} + 1 = \frac{3}{(1 - p)^2} + 1 =: M.
$$
Since $f(\partial\mathbb{D}(p, r)) \subset \mathbb{D}(0, M)$ and $\lim_{z \to p} |f(z)| = \infty$, the image domain $f(\Omega_r)$ contains the exterior region $\{w \in \mathbb{C} : |w| > M\}$. Given any $R > 0$, set $w_0 := M + R$. For every $w \in \mathbb{D}(w_0, R)$, the reverse triangle inequality yields
$$
    |w| \ge |w_0| - |w - w_0| > (M + R) - R = M,
$$
so $\mathbb{D}(w_0, R) \subset f(\Omega_r)$. Because $f$ is univalent on $\Omega_r$, the subdomain $U := f^{-1}(\mathbb{D}(w_0, R)) \cap \Omega_r \subseteq \mathbb{D} \setminus \{p\}$ is mapped univalently onto $\mathbb{D}(w_0, R)$. As $R > 0$ is arbitrary, it follows that $B_f = \infty$.
\end{example}


As Example~\ref{sp3-ex-05} illustrates, the singular principal part $(z - p)^{-1}$ dominates the regular part of any mapping in $Har_p(\mathbb{D})$ on sufficiently small disks near $p$, guaranteeing univalence alongside arbitrarily large image disks. Our main result establishes that this property holds without exception throughout the entire class $Har_p(\mathbb{D})$.

\begin{theorem}\label{sp3-t-70}
    If $f \in Har_p(\mathbb{D})$ then the Bloch radius $B_f$ is infinite.
\end{theorem}

\begin{proof}
Let $f = h + \overline{g} \in \operatorname{Har}_p(\mathbb{D})$. By definition, $h$ is analytic in $\mathbb{D}\setminus\{p\}$ and has a simple pole at $p \in (0, 1)$, and $g$ is analytic in $\mathbb{D}$. Thus, there exists a non-zero complex residue $m \in \mathbb{C} \setminus \{0\}$, a radius $\delta_0 \in (0, \min\{p, 1-p\})$, and an analytic function $h_0 \colon \mathbb{D}(p, \delta_0) \to \mathbb{C}$ such that for all $z \in \mathbb{D}(p, \delta_0) \setminus \{p\}$,
$$
h(z) = \frac{m}{z - p} + h_0(z).
$$
Because both $h_0$ and $g$ are analytic on the closed disk $\overline{\mathbb{D}(p, \delta_0)} \subset \mathbb{D}$, their derivatives are continuous and hence uniformly bounded on $\overline{\mathbb{D}(p, \delta_0)}$. Set
$$
M_0 := \max\left\{1, \sup_{z \in \overline{\mathbb{D}(p, \delta_0)}} |h_0'(z)|, \, \sup_{z \in \overline{\mathbb{D}(p, \delta_0)}} |g'(z)| \right\} < \infty.
$$

Choose a positive number $r_1$ satisfying 
\begin{equation}\label{s2-055}
r_1<\min\left\{\frac{\delta_0}{4}, \sqrt{\frac{|m|}{36 M_0}}\right\}.
\end{equation}
For each sufficiently small $r \in \left(0, r_1\right)$, consider the closed Euclidean disk
$$
\Delta_r := \overline{\mathbb{D}(p + 2r, r)} = \{ z \in \mathbb{C} : |z - (p + 2r)| \le r \}.
$$
Notice that for any $z \in \Delta_r$, we have
$$
r = 2r - r \le |z - p| \le 2r + r = 3r < \delta_0.
$$
In particular, $p \notin \Delta_r$ and $\Delta_r \subset \mathbb{D}(p, \delta_0) \subset \mathbb{D}$.

\medskip
\textbf{We now show that $f$ is univalent on $\Delta_r$.}  
Let $z_1, z_2 \in \Delta_r$ be distinct points. Because $\Delta_r$ is convex, the line segment $\gamma(t) = (1 - t)z_1 + tz_2$ for $t \in [0, 1]$ lies entirely in $\Delta_r$. We decompose $f(z)$ as
$$
f(z) = \frac{m}{z - p} + E(z), \quad\text{where}~~ E(z) = h_0(z) + \overline{g(z)}.
$$ 
For the principal term $\frac{m}{z - p}$, we have
\begin{equation*}
\left| \frac{m}{z_1 - p} - \frac{m}{z_2 - p} \right| = \frac{|m| |z_1 - z_2|}{|z_1 - p| |z_2 - p|} \ge \frac{|m|}{9r^2} |z_1 - z_2|.
\end{equation*}
For the perturbation term $E(z)$, integrating along the segment $\gamma(t)$ yields
\begin{align*}
|E(z_1) - E(z_2)| 
&= \left|\int_0^1 \frac{d}{dt} E(\gamma(t)) \, dt\right|\\
&= \left|\int_0^1 \left( E_z(\gamma(t))\gamma'(t) + E_{\bar{z}}(\gamma(t))\overline{\gamma'(t)} \right) dt \right|\\
&\le \int_0^1 |\Lambda_E(\gamma(t))| |\gamma'(t)| dt \\
& \le \left( \sup_{z \in [z_1, z_2]} \left( |h_0'(z)| + |g'(z)| \right) \right) |z_1 - z_2|\\
& \le 2M_0 |z_1 - z_2|
\end{align*}
Combining these two estimates via the reverse triangle inequality and using \eqref{s2-055}, we get
\begin{equation}\label{s2-065}
|f(z_1) - f(z_2)| \ge \left( \frac{|m|}{9r^2} - 2M_0 \right) |z_1 - z_2| \ge \frac{|m|}{18r^2} |z_1 - z_2|>0.
\end{equation}
Thus, $f$ is injective on $\Delta_r$. Since $f$ is continuous on $\Delta_r$, by Brouwer's invariance of domain, $f$ maps $\operatorname{int}(\Delta_r)$ homeomorphically onto the simply connected domain $\Omega_r := f(\operatorname{int}(\Delta_r))$.\\

\textbf{We now show that $\Omega_r$ contains an arbitrarily large schlicht disk.}  
Let $z_0 = p + 2r$ be the center of $\Delta_r$, and set $w_0 = f(z_0) \in \Omega_r$. Because $f$ is a homeomorphism on $\Delta_r$, the topological boundary satisfies $\partial \Omega_r = f(\partial \Delta_r)$.\\

For any boundary point $w \in \partial \Omega_r$, there exists $z \in \partial \Delta_r$ such that $w = f(z)$, which means $|z - z_0| = r$. Using the lower bound \eqref{s2-065} for $f(z)$ in $\Delta_r$, we have
$$
|w - w_0| = |f(z) - f(z_0)| \ge \frac{|m|}{18r^2} |z - z_0| = \frac{|m|}{18r}.
$$
Since this holds for every $w \in \partial \Omega_r$, the distance from $w_0$ to $\partial \Omega_r$ satisfies
$$
\operatorname{dist}(w_0, \partial \Omega_r) \ge \frac{|m|}{18r}.
$$
Because $\Omega_r$ is a simply connected domain, it follows that $\Omega_r$ contains the open Euclidean disk
$$
\mathbb{D}\left(w_0, \, \frac{|m|}{18r}\right) \subset \Omega_r \subset f(\mathbb{D}).
$$
Since $f$ is univalent on $\operatorname{int}(\Delta_r)$, this disk is a schlicht disk in $f(\mathbb{D})$ and so
$$
B_f \ge \frac{|m|}{18r}.
$$
Since $r \in \left(0, r_1\right)$ is arbitrary, taking $r \to 0^+$, we obtain
$$
B_f \ge \lim_{r \to 0^+} \frac{|m|}{18r} = \infty,
$$
which proves that $B_f$ is infinite.
\end{proof}


\begin{remark}
For every function $f \in \mathrm{Har}_p(\mathbb{D})$, the infinitude of $B_f$ ensures that its image $f(\mathbb{D})$ contains schlicht disks of arbitrarily large radius. Since the functions covered by Theorems \ref{sp3-t-A01}, \ref{sp3-t-A05}, \ref{sp3-t-A10}, \ref{sp3-t-A50}, \ref{sp3-t-A55} and \ref{sp3-t-A60} as well as the $(K, K')$-elliptic and $K$-quasiregular subclasses studied in \cite{Bhowmik-Sen-2025} form subclasses of $\mathrm{Har}_p(\mathbb{D})$, it follows that under their respective hypotheses, $f(\mathbb{D})$ necessarily contains schlicht disks of arbitrary radius.
\end{remark}

Setting $g \equiv 0$ in Theorem~\ref{sp3-t-70} immediately recovers the corresponding result for meromorphic analytic functions with a simple pole at $p \in (0,1)$ established by the present author in \cite{Ali-Azim-2026}, thereby providing an alternative and new proof in the analytic meromorphic setting.

\begin{corollary}
If $h \in \mathcal{A}(p)$, then $B_h = \infty$. In particular, $B(p) = L(p) = \infty$ for the normalized class $\mathcal{A}_1(p)$.
\end{corollary}

\noindent\textbf{Declarations:\\}

\noindent\textbf{Data availability:}
Data sharing not applicable to this article as no data sets were generated or analyzed during the current study.\\

\noindent\textbf{Authors Contributions:}
All authors contributed equally to the investigation of this problem. The order of authorship is listed alphabetically by their surname. All authors have read and approved the final manuscript.\\

\noindent\textbf{Conflict of interest:} The authors declare that they have no conflict of interest.\\

\noindent\textbf{Funding:} The authors received no financial support for the research.

\end{document}